\documentclass[11pt,twoside]{article}
\usepackage{mathrsfs}
\usepackage{amssymb}
\usepackage{amsmath}
\usepackage[all]{xy}
\usepackage{amsthm}
\usepackage{url}
\numberwithin{equation}{section}

\newtheorem{theorem}{Theorem}[section]
\newtheorem{proposition}[theorem]{Proposition}
\newtheorem{lemma}[theorem]{Lemma}

\newtheorem{corollary}[theorem]{Corollary}
\newtheorem{question}[theorem]{Question}
\newtheorem{theorem*}{Theorem}

\theoremstyle{definition}
\newtheorem{definition}[theorem]{Definition}

\theoremstyle{remark}
\newtheorem{remark}[theorem]{Remark}

\usepackage{paralist}

\numberwithin{equation}{section} \theoremstyle{plain}
\newtheorem*{thm*}{Main Theorem}

\newtheorem*{cor*}{Corollary}

\newtheorem*{lem*}{Lemma}

\newtheorem*{prop*}{Proposition}

\newtheorem*{rem*}{Remark}

\newtheorem*{exa*}{Example}

\newtheorem*{df*}{Definition}

\newtheorem*{conj*}{Conjecture}

\newtheorem*{Fa*}{Fact}

\newtheorem*{Qu*}{Question}
\newtheorem*{ack*}{ACKNOWLEDGEMENTS}

\newcommand{\pf}{\noindent\begin {proof}}
\newcommand{\epf}{\end{proof}}

\newcommand{\Ext}{\mbox{\rm Ext}}
\newcommand{\Hom}{\mbox{\rm Hom}}

\def\Im{\mathop{\rm Im}\nolimits}

\def\mod{\mathop{\rm mod}\nolimits}
\def\Mod{\mathop{\rm Mod}\nolimits}

\def\fd{\mathop{\rm fd}\nolimits}
\def\id{\mathop{\rm id}\nolimits}
\def\pd{\mathop{\rm pd}\nolimits}
\def\max{\mathop{\rm max}\nolimits}
\def\min{\mathop{\rm min}\nolimits}
\def\sup{\mathop{\rm sup}\nolimits}
\def\inf{\mathop{\rm inf}\nolimits}

\def\gldim{\mathop{\rm gl.dim}\nolimits}

\def\FPD{\mathop{\rm FPD}\nolimits}
\def\FGPD{\mathop{\rm FGPD}\nolimits}
\def\FFD{\mathop{\rm FFD}\nolimits}
\def\FGFD{\mathop{\rm FGFD}\nolimits}
\def\FID{\mathop{\rm FID}\nolimits}
\def\FGID{\mathop{\rm FGID}\nolimits}
\def\dom{\mathop{\rm domdim}\nolimits}
\def\fdom{\mathop{\rm fdomdim}\nolimits}
\def\codom{\mathop{\rm codomdim}\nolimits}

\def\Gfd{\mathop{\rm G\text{-}fd}\nolimits}
\def\Gpd{\mathop{\rm G\text{-}pd}\nolimits}

\def\Gid{\mathop{\rm G\text{-}id}\nolimits}

\def\Hom{\mathop{\rm Hom}\nolimits}
\def\Ext{\mathop{\rm Ext}\nolimits}
\def\sup{\mathop{\rm sup}\nolimits}
\def\FFD{\mathop{\rm FFD}\nolimits}
\def\FGFD{\mathop{\rm FGFD}\nolimits}
\def\lim{\mathop{\underrightarrow{\rm lim}}\nolimits}

\def\FPD{\mathop{{\rm FPD}}\nolimits}
\def\FID{\mathop{{\rm FID}}\nolimits}

\begin{document}
\begin{center}
{\large \bf Dominant and Codominant Dimensions over Gorenstein Rings}

\vspace{0.5cm}
Zhenyu Wang and Zhaoyong Huang\\
{\footnotesize\it School of Mathematics, Nanjing University, Nanjing 210093, Jiangsu Province, P.R. China}\\
{\footnotesize\it E-mail: 602024210013@smail.nju.edu.cn (Wang), huangzy@nju.edu.cn (Huang)}

\end{center}


\bigskip
\centerline { \bf  Abstract}
\bigskip
\leftskip10truemm \rightskip10truemm \noindent

Let $R$ be a Gorenstein ring with left and right self-injective dimensions $n\;(\geq 1)$. Then the flat-dominant dimension
of $_RR$ is equal to $n$ if and only if for any (finitely generated) non-flat-injective left $R$-module $M$ with finite flat 
dimension, the sum of the flat and flat-dominant dimensions of $M$ is equal to $n$, 
and if and only if for any (finitely generated) left $R$-module $M$ with flat-dominant dimension at most $n$, 
the sum of the Gorenstein flat and flat-dominant dimensions of $M$ is equal to $n$.
The projective and dual versions of this result are also obtained.
In particular, the above result and its dual version are equivalent.
\vbox to 0.3cm{}
\vbox to 0.2cm{}
\leftskip0truemm \rightskip0truemm

\section{Introduction}

The classical theory of dominant dimension was introduced by Tachikawa \cite{T1} to study QF-3 algebras. 
It is closely related to the famous Nakayama conjecture, which states that any Artinian algebra with 
infinite dominant dimension is self-injective (c.f. \cite{ARS}).
It is known that dominant dimension is useful in classifying certain algebras and studying double centralizer properties,
which play a central role in many parts of algebraic Lie theory, 
see \cite{AS}, \cite{CIM}--\cite{E2}, \cite{FK,GK1,GK2}, \cite{Ho}--\cite{Hu1}, \cite{K}--\cite{KSX}, \cite{Mu,STH,X}, 
and references therein. In particular, 
dominant dimension is closely related to the double centralizer properties associated 
with the Schur--Weyl duality and blocks of the Bernstein--Gelfand--Gelfand category 
of a complex semisimple Lie algebra \cite{FK}. In addition, 
dominant dimension and related Auslander-type conditions also arise in noncommutative algebraic geometry, 
through higher Auslander correspondence and its connections with noncommutative crepant resolutions \cite{Iy2}. 

Let $R$ be a ring. Recall that a left $R$-module $M$ is said to have {\it dominant dimension} at least $n$ if each of the first
$n$ terms in a minimal injective coresolution of $M$ is projective \cite{T1}; analogously, a left $R$-module $M$ is said to 
have {\it flat-dominant dimension} at least $n$ if each of the first
$n$ terms in a minimal injective coresolution of $M$ is flat \cite{Ho,X}. Dually, a left $R$-module $M$ is said to have
{\it codominant dimension} at least $n$ if each of the first $n$ terms in a minimal projective resolution of $M$ 
(if exists) is injective \cite{E1}. 

In commutative algebra, the famous Auslander--Buchsbaum formula
states that if $R$ is a commutative Noetherian local ring and $M$ is a non-zero finitely generated $R$-module 
with finite projective dimension, then the sum of the projective dimension and the depth of $M$ is equal to the depth
of $R$ (\cite[Theorem 3.7]{AB}). Recently, Chen, Iyengar and Marczinzik obtained a non-commutative analogue 
of the Auslander--Buchsbaum formula for minimal Auslander--Gorenstein Artinian algebras, and they proved that 
if $R$ is a minimal Auslander--Gorenstein Artinian algebra and $M$ is a finitely generated non-projective-injective left $R$-module 
with finite projective dimension, then both the sum of the projective and dominant dimensions of $M$ and 
the sum of the injective and codominant dimensions of $M$ are equal to the dominant dimension of $_RR$ (\cite[Corollary 4.4]{CIM}).
The aim of this paper is to extend this result to Noetherian rings as well as obtain its Gorenstein version.

We modify the definition of the codominant dimension as follows: a left $R$-module $M$ is said to have
{\it codominant dimension} at least $n$ if each of the first $n$ terms in a minimal flat resolution of $M$ is injective
(see Section 4). The following is our main result.
Note that for a Gorenstein ring with left and right self-injective dimensions $n$,
all dimensions involved in this result are at most $n$ by \cite[Proposition 1(3)]{IS2}, \cite[Theorem 12.3.1]{EJ} and 
Lemma \ref{lem-2.4}(2) below, respectively.

\begin{theorem}\label{thm-1.1}
Let $R$ be a Gorenstein ring with left and right self-injective dimensions $n\;(\geq 1)$. Then the following assertions hold true. 
\begin{itemize}
\item [$(1)$] The following statements are equivalent.
\begin{itemize}
\item [{\rm (fd-1)}] The flat-dominant dimension of $_RR$ is equal to $n$.
\item[{\rm (fd-2)}] For any (finitely generated) non-flat-injective left $R$-module $M$ with finite flat 
dimension, the sum of the flat and flat-dominant dimensions of $M$ is equal to $n$.
\item[{\rm (fd-3)}] For any (finitely generated) left $R$-module $M$ with flat-dominant dimension at most $n$, 
the sum of the Gorenstein flat and flat-dominant dimensions of $M$ is equal to $n$.
\item[{\rm (cd-1)}] The codominant dimension of the character module of $R_R$ is equal to $n$.
\item[{\rm (cd-2)}] For any non-flat-injective left $R$-module $M$ with finite injective 
dimension, the sum of the injective and codominant dimensions of $M$ is equal to $n$.
\item[{\rm (cd-3)}] For any non-flat-injective cogenerator $M$ for the category of left $R$-modules with finite injective 
dimension, the sum of the injective and codominant dimensions of $M$ is equal to $n$.
\item[{\rm (cd-4)}] For any left $R$-module $M$ with codominant dimension at most $n$, 
the sum of the Gorenstein injective and codominant dimensions of $M$ is equal to $n$.
\item[{\rm (cd-5)}] For any cogenerator $M$ for the category of left $R$-modules with codominant dimension at most $n$, 
the sum of the Gorenstein injective and codominant dimensions of $M$ is equal to $n$.
\end{itemize}
\item [$(2)$] The following statements are equivalent.
\begin{itemize}
\item[{\rm (d-1)}] The dominant dimension of $_RR$ is equal to $n$.
\item[{\rm (d-2)}] For any (finitely generated) non-projective-injective left $R$-module $M$ with finite projective 
dimension, the sum of the projective and dominant dimensions of $M$ is equal to $n$.
\item[{\rm (d-3)}] For any (finitely generated) left $R$-module $M$ with dominant dimension at most $n$, 
the sum of the Gorenstein projective and dominant dimensions of $M$ is equal to $n$.
\end{itemize}
\end{itemize}
\end{theorem}

This paper is organized as follows. In Section 2, we give some terminology and some preliminary results.
In Section 3, we prove the equivalence of (fd-1)--(fd-3) (Theorem \ref{thm-3.9})
and Theorem \ref{thm-1.1}(2) (Theorem \ref{thm-3.10}). 
In Section 4, we prove the equivalence of (cd-1)--(cd-5) (Theorem \ref{thm-4.9}). In Section 5, we prove 
the following result.

\begin{theorem}\label{thm-1.2} {\rm (Theorem \ref{thm-5.2})}
For a left and right Noetherian ring $R$, the flat-dominant dimension of $_RR$ coincides with
the codominant dimension of its character module.
\end{theorem}

By this result, we obtain the equivalence between (fd-1) and (cd-1), and thus Theorem \ref{thm-1.1}(1) follows.

In Theorem \ref{thm-1.1}, the conditions in (1) and those in (2) are not equivalent in general,
and there exists a Noetherian but non-Artinian ring $R$ such that the flat-dominant dimension of $_RR$ 
is equal to one (Remark \ref{rem-3.2}(4)). 
In addition, if $R$ is a left Noetherian ring and the dominant dimension of $_RR$ is at least one, 
then $R$ is a left Artinian ring; and if $R$ is a left and right Noetherian ring and the flat-dominant dimension 
of $_RR$ is at least two, then $R$ is a left and right Artinian ring (Remark \ref{rem-3.11}(2)(3)). In this case, 
it is well known that a left $R$-module is flat if and only if it is projective. 
It follows that all conditions in Theorem \ref{thm-1.1} are equivalent when $n\geq 2$.

\section{Preliminaries}
In this paper, $R$ is an associative rings with unit and all modules are unital, 
$\Mod R$ ($\mod R$) is the category of (finitely generated) left $R$-modules, 
and all subcategories of $\Mod R$ ($\mod R$) involved are full and closed under isomorphisms.
We use $\gldim R$ to denote the global dimension of $R$, and use
$\mathcal{P}(R)$, $\mathcal{I}(R)$ and $\mathcal{F}(R)$ to denote the subcategories of $\Mod R$
consisting of projective, injective and flat modules, respectively.
Let $M\in\Mod R$. We use $\pd_RM$, $\id_RM$ and $\fd_RM$ to denote the projective, injective
and flat dimensions of $M$, respectively. We use
$$0\to M\to E^0(M)\to E^1(M)\to\cdots\to E^i(M)\to\cdots$$
to denote a minimal injective coresolution of $M$. It was proved in \cite[Theorem 3]{BEE} that any
left $R$-module has a flat cover. For a left $R$-module $M$, we call the following exact sequence
$$\cdots \to F_i(M)\buildrel {{\pi}_i} \over \longrightarrow \cdots
\buildrel {{\pi}_2} \over \longrightarrow F_1(M) \buildrel
{{\pi}_1} \over\longrightarrow F_0(M) \buildrel {{\pi}_0}
\over\longrightarrow M \to 0$$ 
a {\it minimal flat resolution} of
$M$, where each ${{\pi}_i}: F_i(M) \to \Im {{\pi}_{i}}$ is a flat
cover of $\Im {{\pi}_{i}}$. For any $n\geq 1$, we use
$\Omega^{-n}(M):=\Im(E^{n-1}(M)\to E^n(M))$ to denote the $n$-th {\it cosyzygy} of $M$, and use
$\Omega^{n}_{\mathcal{F}}(M):=\Im \pi_n$ to denote the $n$-th {\it flat syzygy} of $M$.

\begin{lemma}\label{lem-2.1}
Let $R$ be a left Noetherian ring and $M\in\Mod R$.
If $\Omega^{-1}(M)$ is flat, then $M$ is injective. 
\end{lemma}

\begin{proof} 
Since $\Omega^{-1}(M)$ is flat, the exact sequence
$$0\to M\to E^{0}(M)\to\Omega^{-1}(M)\to 0$$
is pure exact by \cite[Proposition 3.67]{R}. It follows from \cite[Lemmas 3 and 4]{M}
and \cite[Theorem 3]{Me} that $M$ is injective.
\end{proof} 

Let $G$ be a functor from $\Mod R$ to the category of Abelian groups. A sequence in $\Mod R$ is called {\it $G$-exaxt} if it is exact after
applying the functor $G$.

\begin{definition}\label{def-2.2} {\rm (\cite{EJ,H}) 
\begin{itemize} 
\item [$(1)$] A module $M\in \Mod R$ is called {\it Gorenstein projective} if there exists a $\Hom_R(-,\mathcal{P}(R))$-exact exact sequence
$$\cdots\to P_1\to P_0\to P^0\to P^1\to\cdots$$
in $\Mod R$ with all $P_i, P^i$ in $\mathcal{P}(R)$ such that $M\cong\Im(P_0\to P^0)$.
\item [$(2)$] A module $M\in \Mod R$ is called {\it Gorenstein injective} if there exists a $\Hom_R(\mathcal{I}(R),-)$-exact exact sequence
$$\cdots\to I_1\to I_0\to I^0\to I^1\to\cdots$$
in $\Mod R$ with all $I_i, I^i$ in $\mathcal{I}(R)$ such that $M\cong\Im(I_0\to I^0)$.
\item [$(3)$] A module $M\in \Mod R$ is called {\it Gorenstein flat} if there exists an $(\mathcal{I}(R^{op})\otimes_R-)$-exact exact sequence
$$\cdots\to F_1\to F_0\to F^0\to F^1\to\cdots$$
in $\Mod R$ with all $F_i, F^i$ in $\mathcal{F}(R)$ such that $M\cong\Im(F_0\to F^0)$.
\end{itemize}}
\end{definition}

We write
$$\mathcal{GP}(R):=\{M\in\Mod R\mid M\ \text{is Gorenstein projective}\},$$
$$\mathcal{GI}(R):=\{M\in\Mod R\mid M\ \text{is Gorenstein injective}\},$$
$$\mathcal{GF}(R):=\{M\in\Mod R\mid M\ \text{is Gorenstein flat}\}.$$

Let $\mathscr{X}$ be a subcategory of $\Mod R$. Recall from \cite{H} that $\mathscr{X}$ is called 
{\it resolving} if it contains $\mathcal{P}(R)$, and is closed under extensions and kernels of epimorphisms; 
dually, $\mathscr{X}$ is called {\it coresolving} if it contains $\mathcal{I}(R)$, 
and is closed under extensions and cokernels of monomorphisms. By \cite[Theorems 2.5 and 2.6]{H}, 
we have that $\mathcal{GP}(R)$ is resolving and $\mathcal{GI}(R)$ is coresolving.
By \cite[Theorem 4.11]{SS} and \cite[Theorem 2.3]{B}, we have that $\mathcal{GF}(R)$ is resolving.

Let $M\in\Mod R$. If there exists an exact sequence
$$0\to M\to X^0\to X^1\to\cdots\to X^{n-1}$$
in $\Mod R$ with all $X^i$ in $\mathscr{X}$, then we write $M\in\Omega^n_\mathscr{X}(R)$. 
In particular, we write $M\in\Omega^n(R)$ if $\mathscr{X}=\mathcal{P}(R)$.
Dually, we define $\Omega^{-n}_\mathscr{X}(R)$. In particular, we write $\Omega^{-n}(R):=\Omega^{-n}_{\mathcal{I}(R)}(R)$. 
By \cite[Corollary 5.4]{Hu2}, we have
$$\Omega^n(R)=\Omega^n_{\mathcal{GP}(R)}(R),\ \Omega^{-n}(R)=\Omega^{-n}_{\mathcal{GI}(R)}(R)\ \text{and}\ 
\Omega^n_{\mathcal{F}}(R):=\Omega^n_{\mathcal{F}(R)}(R)=\Omega^n_{\mathcal{GF}(R)}(R).$$
The {\it $\mathscr{X}$-projective dimension}
$\mathscr{X}$-$\pd M$ of $M$ is defined as $\inf\{n\mid$ there exists an exact sequence
$$0 \to X_n \to \cdots \to X_1\to X_0 \to M\to 0$$
in $\Mod R$ with all $X_i$ in $\mathscr{X}\}$. If no such an integer exists, then set $\mathscr{X}$-$\pd_RM=\infty$.
Dually, the {\it $\mathscr{X}$-injective dimension} $\mathscr{X}$-$\id M$ of $M$ is defined.
We write
$$\Gpd_RM:=\mathcal{GP}(R)\text{-}\pd M\ (\text{the Gorenstein projective dimension of}\ M),$$
$$\Gid_RM:=\mathcal{GI}(R)\text{-}\id M\ (\text{the Gorenstein injective dimension of}\ M),$$
$$\Gfd_RM:=\mathcal{GF}(R)\text{-}\pd M\ (\text{the Gorenstein flat dimension of}\ M).$$

\begin{lemma}\label{lem-2.3}
It holds that
\begin{itemize}
\item [$(1)$] 
$\pd_RI=\Gpd_RI$ for any injective left $R$-module $I$;
\item [$(2)$] 
if $R$ is a right Noetherian ring with $\id_{R^{op}}R<\infty$, then $\fd_RI=\Gfd_RI$ for any injective left $R$-module $I$;
\item [$(3)$] 
if $R$ is a left Noetherian ring with $\id_{R}R<\infty$, then $\id_RF=\Gid_RF$ for any flat left $R$-module $F$.
\end{itemize}
\end{lemma}

\begin{proof}
The assertion (1) follows from \cite[Theorem 5.6(b)]{Hu3}.

(2) Let $I\in\Mod R$ be injective. 
Since $R$ is a right Noetherian ring with $\id_{R^{op}}R<\infty$,
we have $\fd_{R}I\leq\id_{R^{op}}R<\infty$ by \cite[Proposition 1]{I} (cf. \cite[Lemma 17.2.4(1)]{Hu1}). 
Thus $\fd_RI=\Gfd_RI$ by \cite[Theorem 4.19(1)]{Hu4}.

(3) Let $F\in\Mod R$ be flat. Then $F$ is a direct limit of finitely generated free left $R$-modules by \cite[Theorem 5.40]{R}.
Since $R$ is a left Noetherian ring with $\id_{R}R<\infty$,
we have $\id_{R}F\leq\id_RR<\infty$ by \cite[Theorem 1.1]{Ba}. Thus $\id_RF=\Gid_RF$ by \cite[Theorem 5.10(d)]{Hu3}.
\end{proof}

We write
$$\mathscr{X}\text{-}\FPD R:=\sup\{\mathscr{X}\text{-}\pd M\mid M\in\Mod R\ \text{with}\ \mathscr{X}\text{-}\pd M<\infty\},$$
$$\mathscr{X}\text{-}\FID R:=\sup\{\mathscr{X}\text{-}\id M\mid M\in\Mod R\ \text{with}\ \mathscr{X}\text{-}\id M<\infty\}.$$
In particular, we write
$$\FPD R:=\sup\{\pd_RM\mid M\in\Mod R\ \text{with}\ \pd_RM<\infty\},$$
$$\FID R:=\sup\{\id_RM\mid M\in\Mod R\ \text{with}\ \id_RM<\infty\},$$
$$\FFD R:=\sup\{\fd_RM\mid M\in\Mod R\ \text{with}\ \fd_RM<\infty\},$$
$$\FGPD R:=\sup\{\Gpd_RM\mid M\in\Mod R\ \text{with}\ \Gpd_RM<\infty\},$$
$$ \FGID R:=\sup\{\Gid_RM\mid M\in\Mod R\ \text{with}\ \Gid_RM<\infty\},$$
$$\FGFD R:=\sup\{\Gfd_RM\mid M\in\Mod R\ \text{with}\ \Gfd_RM<\infty\}.$$

Recall that a left and right Noetherian ring is called {\it Gorenstein} if its left and right self-injective dimensions are finite.
The following result should be known to experts.

\begin{lemma}\label{lem-2.4}
\begin{itemize}
\item[]
\item [$(1)$] It holds that 
$$\FPD R=\FGPD R,\ \ \FID R=\FGID R\ \ \text{and}\ \ \FFD R=\FGFD R.$$
\item [$(2)$]
If $R$ is a Gorenstein ring with $\id_RR=\id_{R^{op}}R=n$, then 
$$\FPD R=\FGPD R=\FID R=\FGID R=\FFD R=\FGFD R=n.$$
\end{itemize}
\end{lemma}

\begin{proof} 
(1) These three equalities follow from \cite[Theorems 2.28 and 2.29]{H} and \cite[Theorem 4.19(3)]{Hu4}, respectively. 

(2) Since $R$ is a Gorenstein ring with $\id_RR=\id_{R^{op}}R=n$, we have 
$$\max\{\FPD R,\FID R, \FFD R\}\leq n$$
by \cite[Theorem 9.1.10]{EJ}. Since $\id_RR=n$, we have $\FID R\geq n$. On the other hand, we have
$\FPD R\geq n$ and $\FFD R\geq n$ by \cite[Proposition 1(3)]{IS2}. Thus 
$$\FPD R=\FID R=\FFD R=n.$$
By (1), the assertion follows.
\end{proof} 

\begin{definition}\label{def-2.5}
{\rm Let $M\in\Mod R$. 
\begin{itemize} 
\item [$(1)$] (\cite{T1}) The number 
$$\dom M:=\inf\{n\geq 0\mid E^n(M)\ \text{is not projective}\}$$
is called the {\it dominant dimension} of $M$. If no such $n$ exists, then set $\dom M=\infty$.
\item [$(2)$] (\cite{Ho,X}) The number
$$\fdom M:=\inf\{n\geq 0\mid E^n(M)\ \text{is not flat}\}$$
is called the {\it flat-dominant dimension} of $M$. If no such $n$ exists, then set $\fdom M=\infty$.
\end{itemize}}
\end{definition}

\section{Dominant and flat-dominant dimensions}

First of all, we introduce the following notions,
which provide convenience for unifying the statements and proofs of certain results.

\begin{definition}\label{def-3.1}
{\rm Let $\mathscr{C}$ be a subcategory of $\Mod R$ and let $l,n>0$.
\begin{itemize} 
\item [$(1)$] A module $M\in\Mod R$ is said to satisfy the {\it $\mathscr{C}$-$(l,n)$-condition} 
if $\mathscr{C}$-$\pd E^i(M)<l$ for any $0\leq i<n$. We say that the {\it $\mathscr{C}$-dominant dimension} $\mathscr{C}$-$\dom M$ of $M$
is at least $n$ if it satisfies the $\mathscr{C}$-$(1,n)$-condition.
\item [$(2)$] 
A subcategory $\mathscr{X}$ of $\Mod R$ is said to satisfy the {\it $\mathscr{C}$-$(l,n)$-condition} 
if any module in $\mathscr{X}$ satisfies the $\mathscr{C}$-$(l,n)$-condition.
\item [$(3)$] When $\mathscr{C}=\mathcal{F}(R)$, the $\mathscr{C}$-$(l,n)$-condition is called the {\it $(l,n)$-condition}.
When $\mathscr{C}=\mathcal{P}(R)$, the $\mathscr{C}$-$(l,n)$-condition is called the {\it strong $(l,n)$-condition}.
\end{itemize}}
\end{definition}

Let $R$ be a left and right Noetherian ring. Then $_RR$ satisfies the $(l,n)$-condition if and only if the ring $R$
satisfies the $(l,n)$-condition in the sense of \cite{Iy1}.

\begin{remark}\label{rem-3.2}
Let $M\in\Mod R$. Then
\begin{itemize}
\item [$(1)$] 
It holds that $\dom M=\mathcal{P}(R)$-$\dom M$ and $\fdom M=\mathcal{F}(R)$-$\dom M$.
\item [$(2)$] 
By Lemma \ref{lem-2.3}(1), we have that the strong $(l,n)$-condition and the $\mathcal{GP}(R)$-$(l,n)$-condition coincide;
in particular, we have $\dom M=\mathcal{GP}(R)$-$\dom M$. 
\item [$(3)$]
If $R$ is a right Noetherian ring with $\id_{R^{op}}R<\infty$,
then by Lemma \ref{lem-2.3}(2), we have that the $(l,n)$-condition and the $\mathcal{GF}(R)$-$(l,n)$-condition coincide;
in particular, we have $\fdom M=\mathcal{GF}(R)$-$\dom M$.
\item [$(4)$]
It holds that $\dom M\leq\fdom M$ with equality if $R$ is a left perfect ring. 
But, $\dom M\neq\fdom M$ in general. For example, if $R$ is a principal ideal domain but not a field,
then the $\gldim R=1$, and the fractional field of $R$ as an $R$-module is the injective envelope 
of $R$, which is flat but not projective. Thus $\dom{_RR}=0$ and $\fdom{_RR}=1$.
\item [$(5)$] 
If $M$ satisfies the strong $(l,n)$-condition, then it satisfies the $(l,n)$-condition. But, the converse does not holds true
in general, see (4).
\end{itemize}
\end{remark}

In the rest of this section, assume that $\mathscr{C}$ is a resolving subcategory of $\Mod R$ closed under direct summands.
 
\begin{proposition}\label{prop-3.3}
Let $\mathscr{X}$ be a subcategory of $\Mod R$ satisfying the $\mathscr{C}$-$(l,n)$-condition and $M\in\Mod R$. 
\begin{itemize} 
\item [$(1)$]
If $\mathscr{X}$-$\pd M=t\leq n$, then $M$ satisfies the $\mathscr{C}$-$(l,n-t)$-condition.
\item [$(2)$] 
If $M\in\Omega_{\mathscr{X}}^s(R)$, then $M$ satisfies the $\mathscr{C}$-$(l,m)$-condition with $m=\min\{n,s\}$.
\end{itemize} 
\end{proposition}

\begin{proof}
(1) Suppose $\mathscr{X}$-$\pd M=t\leq n$.
The case for $t=n$ is trivial. Now suppose that $M\in\Mod R$ and 
$$0\to X_t\to\cdots\to X_1\to X_0\to M\to 0$$
is an exact sequence in $\Mod R$ with $t<n$ all $X_i$ in $\mathscr{X}$.
By \cite[Corollary 3.5]{Hu2}, we get the following exact sequence
$$0\to M\to Q\to\oplus_{i=0}^tE^{i+1}(X_{i})
\to\oplus_{i=0}^tE^{i+2}(X_{i})\to\cdots\to\oplus_{i=0}^tE^{i+(n-t-1)}(X_{i})\to\cdots$$
in $\Mod R$, where $Q$ is a direct summand of $\oplus_{i=0}^tE^{i}(X_{i})$.
Since all $X_i$ satisfy the $\mathscr{C}$-$(l,n)$-condition, we have 
$$\mathscr{C}\text{-}\pd\oplus_{i=0}^tE^{i+j}(X_{i})<l\ \text{for any}\ 1\leq j\leq n-t-1$$
$$\text{and}\ \mathscr{C}\text{-}\pd\oplus_{i=0}^tE^{i}(X_{i})<l,
\ \text{and hence}\ \mathscr{C}\text{-}\pd Q<l\ \text{by \cite[Lemma 2.1(1)]{Hu6}}.$$
It follows that $\mathscr{C}$-$\pd E^j(M)<l$ for any $0\leq j\leq n-t-1$,
and thus $M$ satisfies the $\mathscr{C}$-$(l,n-t)$-condition.

(2) Suppose $M\in\Omega_{\mathscr{X}}^s(R)$. Then there exists an exact sequence
$$0\to M\to X^0\to X^1\to\cdots\to X^{s-1}$$
in $\Mod R$ with $X^j$ in $\mathscr{X}$. By \cite[Corollary 3.9]{Hu2}, we get the following exact sequence
$$0\to M\to E^0(X^0)\to E^1(X^0)\oplus E^0(X^1)\to\cdots\to\oplus^{s-1}_{i=0}E^i(X^{s-1-i})
\to\oplus^{s}_{i=0}E^i(X^{s-i})\to\cdots$$
in $\Mod R$. It is an injective coreolution of $M$.
Since all $X^j$ satisfy the $\mathscr{C}$-$(l,n)$-condition and $m=\min\{n,s\}$, 
it follows that $\mathscr{C}$-$\pd\oplus^{j}_{i=0}E^i(X^{j-i})<l$ for any $0\leq j\leq m-1$. 
Since $E^j(M)$ is a direct summand of $\oplus^{j}_{i=0}E^i(X^{j-i})$ for any $j\geq 0$, 
it follows from \cite[Lemma 2.1(1)]{Hu6} that $\mathscr{C}$-$\pd E^j(M)<l$ for any $0\leq j\leq m-1$, 
and thus $M$ satisfies the $\mathscr{C}$-$(l,m)$-condition.
\end{proof}

As a consequence, we get the following result.

\begin{corollary}\label{cor-3.4}
Let $R$ be a left Noetherian ring and $M\in\Mod R$. 
\begin{itemize} 
\item [$(1)$]
Assume that $_RR$ satisfies the strong $(l,n)$-condition. It holds that 
\begin{itemize} 
\item [$(1.1)$]
if $\Gpd_RM=t\leq n$, then $M$ satisfies the strong $(l,n-t)$-condition;
\item [$(1.2)$]
if $M\in\Omega^s(R)$, then $M$ satisfies the strong $(l,m)$-condition with $m=\min\{n,s\}$.
\end{itemize} 
\item [$(2)$]
Assume that $_RR$ satisfies the $(l,n)$-condition. It holds that 
\begin{itemize} 
\item [$(2.1)$]
if $\Gfd_RM=t\leq n$, then $M$ satisfies the $(l,n-t)$-condition;
\item [$(2.2)$]
if $M\in\Omega_{\mathcal{F}}^s(R)$, then $M$ satisfies the $(l,m)$-condition with $m=\min\{n,s\}$.
\end{itemize} 
\end{itemize} 
\end{corollary}

\begin{proof}
(1) If $_RR$ satisfies the strong $(l,n)$-condition,  
then all projective left $R$-modules satisfy the strong $(l,n)$-condition by using \cite[Theorem 1.1]{Ba}.
It follows from Proposition \ref{prop-3.3}(2) that 
all Gorenstein projective left $R$-modules satisfy the strong $(l,n)$-condition.
Now putting $\mathscr{X}=\mathcal{GP}(R)$ and $\mathscr{X}=\mathcal{P}(R)$ in 
Proposition \ref{prop-3.3}(1)(2), respectively,
the assertion follows.

(2) If $_RR$ satisfies the $(l,n)$-condition, 
then all flat left $R$-modules satisfy the $(l,n)$-condition by \cite[Corollary 3.2]{Hu5}.
It follows from Proposition \ref{prop-3.3}(2) that 
all Gorenstein flat left $R$-modules satisfy the $(l,n)$-condition.
Now putting $\mathscr{X}=\mathcal{GF}(R)$ and $\mathscr{X}=\mathcal{F}(R)$ in 
Proposition \ref{prop-3.3}(1)(2), respectively,
the assertion follows. 
\end{proof}

According to Remark \ref{rem-3.2}(1), we obtain the following two corollaries 
by putting $l=1$ in Corollary \ref{cor-3.4}(1)(2).

\begin{corollary}\label{cor-3.5}
Let $R$ be a left Noetherian ring. Then the following statements are equivalent.
\begin{itemize} 
\item [$(1)$]
$\dom{_RR}=\infty$ if and only if $\dom M=\infty$ for any $M\in\Mod R$ with $\Gpd_RM<\infty$.
\item [$(2)$]
$\fdom{_RR}=\infty$ if and only if $\fdom M=\infty$ for any $M\in\Mod R$ with $\Gfd_RM<\infty$.
\end{itemize} 
\end{corollary}

\begin{corollary}\label{cor-3.6}
Let $R$ be a left Noetherian ring and $M\in\Mod R$. Then 
\begin{itemize}
\item [$(1)$] 
$\pd_RM+\dom M\geq\Gpd_RM+\dom M\geq \dom{_RR}$;
\item [$(2)$] 
$\fd_RM+\fdom M\geq\Gfd_RM+\fdom M\geq \fdom{_RR}$.
\end{itemize}
\end{corollary}

We need the following result.

\begin{lemma}\label{lem-3.7}
If $M\in\Mod R$ satisfies the $\mathscr{C}$-$(l,n)$-condition (where $n$ is a positive integer or infinite)
and $l\leq\mathscr{C}$-$\pd M<\infty$, then 
$$\mathscr{C}\text{-}\FPD R\geq\mathscr{C}\text{-}\pd M+n.$$
\end{lemma}

\begin{proof}
Since $M$ satisfies the $\mathscr{C}$-$(l,n)$-condition, we have $\mathscr{C}$-$\pd E^i(M)< l$ for any $0\leq i<n$. 
Consider the following exact sequence 
$$0\rightarrow M\rightarrow E^0(M) \rightarrow E^1(M) \rightarrow\cdots\to E^{n-1}(M) \rightarrow \Omega^{-n}(M)\rightarrow 0,$$
Since $\mathscr{C}$-$\pd M\geq l$, it follows from \cite[Theorem 3.2(2.3)]{Hu4} that  
$\mathscr{C}$-$\pd\Omega^{-n}(M)=\mathscr{C}$-$\pd M+n$, and thus $\mathscr{C}\text{-}\FPD R\geq\mathscr{C}$-$\pd M+n$.
\end{proof}

The assertion (1.2) in the following result was proved in \cite[Proposition 4.3(1)]{CIM} when $R$ is an Artinian algebra.

\begin{proposition}\label{prop-3.8}
The following assertions hold true.
\begin{itemize}
\item [$(1)$] Let $R$ be a left Noetherian ring and $M\in\Mod R$.
\begin{itemize}
\item [$(1.1)$] Assume $\mathscr{C}\subseteq\mathcal{F}(R)$.
If $\mathscr{C}$-$\pd M<\infty$ and $M\notin\mathscr{C}\cap\mathcal{I}(R)$, then 
$$\mathscr{C}\text{-}\pd M+\mathscr{C}\text{-}\dom M\leq\mathscr{C}\text{-}\FPD R.$$
\item [$(1.2)$] 
If $\pd_RM<\infty$ and $M$ is not projective-injective, then 
$$\pd_RM+\dom M\leq\FPD R.$$ 
\item [$(1.3)$] 
If $\fd_RM<\infty$ and $M$ is not flat-injective, then 
$$\fd_RM+\fdom M\leq\FFD R.$$ 
\end{itemize}
\item [$(2)$] 
If $\dom M\leq \FPD R$ and $\Gpd_RM<\infty$, then 
$$\Gpd_RM+\dom M\leq\FPD R.$$ 
\item [$(3)$] 
Let $R$ be a right Noetherian ring with $\id_{R^{op}}R<\infty$. If $\fdom M\leq \FFD R$ and $\Gfd_RM<\infty$, then 
$$\Gfd_RM+\fdom M\leq\FFD R.$$
\end{itemize}
\end{proposition}

\begin{proof}  
(1.1) If $M\notin\mathscr{C}$, the assertion follows from Lemma \ref{lem-3.7} by putting $l=1$.
    
Suppose that $M\in\mathscr{C}$. Then $M$ is not injective by assumption. 
If $\mathscr{C}\text{-}\dom M=0$, then the assertion follows since $\mathscr{C}$-$\pd M<\infty$. 

Now suppose $\mathscr{C}\text{-}\dom M\geq 1$ (that is, $E^0(M)\in\mathscr{C}$).
Then $\mathscr{C}$-$\pd\Omega^{-1}(M)\leq 1$. 
If $\Omega^{-1}(M)\in\mathscr{C}(\subseteq\mathcal{F}(R))$, then $M$ is injective by Lemma \ref{lem-2.1}. It is a contradiction. 
Thus $\mathscr{C}$-$\pd\Omega^{-1}(M)=1$.

If $\mathscr{C}$-$\dom M=\infty$, then $\mathscr{C}$-$\pd\Omega^{-n}(M)=n$ for any $n\geq 1$ by \cite[Theorem 3.2(2.3)]{Hu4}, 
and thus $\mathscr{C}\text{-}\FPD R=\infty$. 
If $\mathscr{C}$-$\dom M=n<\infty$, then $\mathscr{C}$-$\pd\Omega^{-n}(M)=n$ by \cite[Theorem 3.2(2.3)]{Hu4} again, 
and thus $\mathscr{C}\text{-}\FPD R\geq n=\mathscr{C}$-$\dom M$.

By putting $\mathscr{C}=\mathcal{P}(R)$ (respectively, $\mathcal{F}(R)$) in (1.1), we get the assertion (1.2) (respectively, (1.3)). 

(2) If $M$ is Gorenstein projective, then the assertion follows by assumption. Now suppose $1\leq\Gpd_RM<\infty$.
When $\FPD R=\infty$, there is nothing to prove.  
Suppose $\dom M=n\leq \FPD R<\infty$. It follows from Remark \ref{rem-3.2}(2) that $\mathcal{GP}(R)$-$\dom M=\dom M=n$
and $M$ satisfies the $\mathcal{GP}(R)$-$(1,n)$-condition. Thus we have
\begin{align*}
&\Gpd_RM+\dom M=\Gpd_RM+\mathcal{GP}(R)\text{-}\dom M=\Gpd_RM+n\\
\leq & \FGPD R\ \ \ \text{(by putting}\ \mathscr{C}=\mathcal{GP}(R)\ \text{in Lemma \ref{lem-3.7})}\\
= & \FPD R\ \ \ \ \ \text{(by Lemma \ref{lem-2.4}(1))}.
\end{align*}

(3) It is similar to (2).
\end{proof}

The equivalence $(1)\Longleftrightarrow (3)$ in the following result was proved in \cite[Corollary 4.4]{CIM} when $R$ is an Artinian 
Gorenstein algebra.

\begin{theorem}\label{thm-3.9}
Let $R$ be a Gorenstein ring with $\id_RR=\id_{R^{op}}R=n\geq 1$. Then the following statements are equivalent.
\begin{itemize}
\item [$(1)$] $\fdom{_RR}=n$.
\item[$(2)$] For any $M\in\Mod R$ that is not flat-injective and $\fd_RM<\infty$, we have
$$\fd_RM+\fdom M=n.$$
\item[$(3)$] For any $M\in\mod R$ that is not flat-injective and $\fd_RM<\infty$, we have
$$\fd_RM+\fdom M=n.$$
\item[$(4)$] For any $M\in\Mod R$ with $\fdom M\leq n$, we have
$$\Gfd_RM+\fdom M=n.$$
\item[$(5)$] For any $M\in\mod R$ with $\fdom M\leq n$, we have
$$\Gfd_RM+\fdom M=n.$$
\item[$(6)$] For any (finitely generated) Gorenstein flat left $R$-modules $M$ with $\fdom M\leq n$, we have
$$\fdom M=n.$$
\end{itemize}
\end{theorem}

\begin{proof}
The implications $(2)\Longrightarrow (3)$, $(4)\Longrightarrow (5)+(6)$ are trivial.

$(3)\Longrightarrow (1)$ Since $_RR$ is not flat-injective by assumption, 
the assertion (1) follows by putting $M=R$ in (3).

Since $R$ is a Gorenstein ring with $\id_RR=\id_{R^{op}}R=n\geq 1$, we have 
$\fd_RE^n(_RR)=n$ by \cite[Proposition 1(3)]{IS2}, and hence $\fdom{_RR}\leq n$. 
Thus the assertion (1) follows by putting $M={_RR}$ in either (5) or (6).
This proves $(5)\Longrightarrow (1)$ and $(6)\Longrightarrow (1)$.

$(1)\Longrightarrow (2)$ 
Let $M\in\Mod R$ that is not flat-injective and $\fd_RM<\infty$.
By (1) and Corollary \ref{cor-3.6}(2), we have 
$$\fd_RM+\dom M\geq\fdom{_RR}=n.$$
Since $R$ is a Gorenstein ring with $\id_RR=\id_{R^{op}}R=n$, we have
$$\fd_RM+\fdom M\leq \FFD R=n$$
by Proposition \ref{prop-3.8}(1.3) and Lemma \ref{lem-2.4}(2). Thus $\fd_RM+\fdom M=n$.

$(1)\Longrightarrow (4)$ 
Let $M\in\Mod R$ with $\fdom M\leq n$. 
By (1) and Corollary \ref{cor-3.6}(2), we have 
$$\Gfd_RM+\fdom M\geq\fdom{_RR}=n.$$
Since $R$ is a Gorenstein ring with $\id_RR=\id_{R^{op}}R=n$, 
it follows from \cite[Theorem 1.2]{Hu4} that $\Gfd_RM\leq n$. Then
$$\Gfd_RM+\fdom M\leq\FFD R=n$$
by Proposition \ref{prop-3.8}(3) and Lemma \ref{lem-2.4}(2).
It follows that $\Gfd_RM+\fdom M=n$.
\end{proof}

Similarly, we obtain the following result.

\begin{theorem}\label{thm-3.10}
Let $R$ be a Gorenstein ring with $\id_RR=\id_{R^{op}}R=n\geq 1$. Then the following statements are equivalent.
\begin{itemize}
\item [$(1)$] $\dom{_RR}=n$.
\item[$(2)$] For any $M\in\Mod R$ that is not projective-injective and $\pd_RM<\infty$, we have
$$\pd_RM+\dom M=n.$$
\item[$(3)$] For any $M\in\mod R$ that is not projective-injective and $\pd_RM<\infty$, we have
$$\pd_RM+\dom M=n.$$
\item[$(4)$] For any $M\in\Mod R$ with $\dom M\leq n$, we have
$$\Gpd_RM+\dom M=n.$$
\item[$(5)$] For any $M\in\mod R$ with $\dom M\leq n$, we have
$$\Gpd_RM+\dom M=n.$$
\item[$(6)$] For any (finitely generated) Gorenstein projective left $R$-modules $M$ with $\dom M\leq n$, we have
$$\dom M=n.$$
\end{itemize}
\end{theorem}

We end this section by the following remark.

\begin{remark}\label{rem-3.11}
\begin{itemize}
\item[]
\item [$(1)$]
Note that if $R$ is a Gorenstein ring, then any Gorenstein projective left $R$-module is Gorenstein flat,
and a finitely generated left $R$-module is Gorenstein flat if and only if it is Gorenstein projective
(\cite[Corollaries 10.3.10 and 10.3.11]{EJ}).
It should be pointed out that the conditions in Theorem \ref{thm-3.9} and those in Theorem \ref{thm-3.10}
are not equivalent in general, even when $\gldim R<\infty$; see Remark \ref{rem-3.2}(4).
\item [$(2)$]
Let $R$ be a left Noetherian ring. If $\dom{_RR}\geq 1$, then $R$ is a left Artinian ring
by \cite[Lemma 6.1 and Proposition 6.3]{T2}. In this case, we have $\dom M=\fdom M$
for any $M\in\Mod R$. 
\item [$(3)$]
Let $R$ be a left and right Noetherian ring. If $\fdom{_RR}\geq 2$, 
then $R$ is a left and right Artinian ring by \cite[Proposition 7]{IS1}; in this case, 
all the conditions in Theorem \ref{thm-3.9} and those in Theorem \ref{thm-3.10}
are equivalent. On the other hand, there exists a Noetherian but non-Artinian ring $R$ such that 
$\fdom{_RR}=1$ by Remark \ref{rem-3.2}(4).  
\end{itemize}
\end{remark}

\section{Codominant dimension}

The notions and results in this section are essentially dual to those in Section 3; however, the proofs do not always follow this duality. 
For instance, while Propositions \ref{prop-3.3} and \ref{prop-4.3} play analogous dual roles in their respective sections, 
their proofs differ significantly.

\begin{definition}\label{def-4.1}
{\rm Let $\mathscr{C}$ be a subcategory of $\Mod R$ and let $l,n>0$.
\begin{itemize} 
\item [$(1)$] A module $M\in\Mod R$ is said to satisfy the {\it $\mathscr{C}$-$(l,n)$-cocondition} 
if $\mathscr{C}$-$\id F_i(M)<l$ for any $0\leq i<n$. We say that the {\it $\mathscr{C}$-codominant dimension} $\mathscr{C}$-$\codom M$ of $M$
is at least $n$ if it satisfies the $\mathscr{C}$-$(1,n)$-cocondition.
\item [$(2)$] 
A subcategory $\mathscr{X}$ of $\Mod R$ is said to satisfy the {\it $\mathscr{C}$-$(l,n)$-cocondition} 
if any module in $\mathscr{X}$ satisfies the $\mathscr{C}$-$(l,n)$-cocondition.
\item [$(3)$] When $\mathscr{C}=\mathcal{I}(R)$, the $\mathscr{C}$-$(l,n)$-cocondition is called the {\it $(l,n)$-cocondition}.
For any $M\in\Mod R$, we call
$$\codom M:=\mathcal{I}(R)\text{-}\codom M$$
the {\it codominant dimension} of $M$.
\end{itemize}}
\end{definition}

For an $R$-module $M$, recall that $M^+:=\Hom_{\mathbb{Z}}(-, \mathbb{Q}/\mathbb{Z})$ is called the {\it character module} of $M$,
where $\mathbb{Z}$ is the additive group of integers and $\mathbb{Q}$ is the additive group of rational numbers.
We write $R^+:=(R_R)^+$.

\begin{remark}\label{rem-4.2}
\begin{itemize}
\item[]
\item [$(1)$] 
If $R$ is a left Noetherian ring with $\id_{R}R<\infty$,
then by Lemma \ref{lem-2.3}(3), we have that the $(l,n)$-cocondition and the $\mathcal{GI}(R)$-$(l,n)$-cocondition coincide;
in particular, we have $\codom M=\mathcal{GI}(R)$-$\codom M$ for any $M\in\Mod R$. 
\item [$(2)$]
When $R$ is a left perfect ring, the codominant dimension defined above is consistent with that defined in \cite{E1}.  
\item [$(3)$] 
Let $R$ be a right coherent ring and let $E$ be an injective cogenerator for $\Mod R$. We claim that 
\begin{itemize}
\item [(a)] if $E$ satisfies the $(l,n)$-cocondition, 
then so does any injective left $R$-module $I$;  
\item [(b)] for any injective left $R$-module $I$, we have 
$$\codom E\leq\codom I;$$
\item [(c)] it holds that
$$\codom E=\codom R^+.$$
\end{itemize}
Since $I$ is an injective left $R$-module, there exists a set $J$ such that $I$ is a direct summand of $E^J$.
It follows from \cite[Proposition 5.5.4]{EJ} that $F_i(I)$ is a direct summand of $F_i(E^J)$ for any $i\geq 0$.
On the other hand, by the proof of \cite[Lemma 5.3.18]{EJ}, we have that 
$$\cdots \to F_i(E)^J\to\cdots\to F_1(E)^J\to F_0(E)^J\to E^J\to 0$$ 
a $\Hom_R(\mathcal{F}(R),-)$-exact flat resolution of $E^J$. Thus $F_i(E^J)$ is a direct summand of $F_i(E)^J$
for any $i\geq 0$. Since $E$ satisfies the $(l,n)$-cocondition, we have 
$$\id_RF_i(I)\leq\id_RF_i(E^J)\leq \id_RF_i(E)^J=\id_RF_i(E)<l$$ 
for any $0\leq i\leq n-1$. Thus $I$ satisfies the $(l,n)$-cocondition. This proves (a). By putting $l=1$ in (a),
we obtain (b). Since $R^+$ is an injective cogenerator for $\Mod R$, the assertion (c) follows from (b).
\end{itemize}
\end{remark}

In the rest of this section, assume that $\mathscr{C}$ is a coresolving subcategory of $\Mod R$ closed under direct summands.
 
\begin{proposition}\label{prop-4.3}
Let $\mathscr{X}$ be a subcategory of $\Mod R$ satisfying the $\mathscr{C}$-$(l,n)$-cocondition and $M\in\Mod R$. 
\begin{itemize} 
\item [$(1)$]
If $\mathscr{X}$-$\id M=t\leq n$ and there exists a resolving subcategory $\mathscr{D}$ of $\Mod R^{op}$ closed under direct summands
such that the following conditions are satisfied:
\begin{enumerate}
\item[$(a)$] For a module $C\in\Mod R$, it holds that $C\in\mathscr{C}$ if and only if $C^+\in\mathscr{D}$,
\item[$(b)$] For a module $D\in\Mod R^{op}$, it holds that $D\in\mathscr{D}$ if and only if $D^+\in\mathscr{C}$,
\end{enumerate} 
then $M$ satisfies the $\mathscr{C}$-$(l,n-t)$-cocondition.
\item [$(2)$] 
If there exists a $\Hom_R(\mathcal{F}(R),-)$-exact exact sequence
$$X_{s-1}\to\cdots\to X_1\to X_0\to M\to 0$$
in $\Mod R$ with all $X_j$ in $\mathscr{X}$, 
then $M$ satisfies the $\mathscr{C}$-$(l,m)$-cocondition with $m=\min\{n,s\}$.
\end{itemize} 
\end{proposition}

\begin{proof}
(1) Suppose $\mathscr{X}$-$\id M=t\leq n$.
The case for $t=n$ is trivial. Now suppose that $M\in\Mod R$ and 
$$0\to M\to X^0\to X^1\to\cdots\to X^t\to 0$$
is an exact sequence in $\Mod R$ with $t<n$ and all $X^i$ in $\mathscr{X}$.
By \cite[Remark 2.3(3) and Corollary 3.3]{Hu2}, we get the following $\Hom_R(\mathcal{F}(R),-)$-exaxt exact sequence
$$\cdots\to\oplus_{i=0}^tF_{i+(n-t-1)}(X^{i})\to\cdots\to\oplus_{i=0}^tF_{i+2}(X^{i})\to
\oplus_{i=0}^tF_{i+1}(X^{i})\to F\to M\to 0\eqno{(4.1)}$$
and an exact sequence
$$0\to F\to\oplus_{i=0}^tF_{i}(X^{i})\to\oplus_{i=1}^tF_{i-1}(X^{i})\to\cdots\to 
F_1(X^t)\oplus F_0(X^{t-1})\to F_0(X^t)\to 0\eqno{(4.2)}$$
in $\Mod R$. It follows from \cite[Proposition 3.67]{R} and \cite[Proposition 5.3.8]{EJ} that
the exact sequence (4.2) is pure exact and $F^+$ is a direct summand of $[\oplus_{i=0}^tF_{i}(X^{i})]^+$.
Since all $X^i$ satisfy the $\mathscr{C}$-$(l,n)$-cocondition, we have 
$$\mathscr{C}\text{-}\id\oplus_{i=0}^tF_{i+j}(X^{i})<l\ \text{for any}\ 1\leq j\leq n-t-1,\ \text{and}\ 
\mathscr{C}\text{-}\id\oplus_{i=0}^tF_{i}(X^{i})<l.$$
By \cite[Lemma 2.1(1) and Proposition 4.1(1)]{Hu6}, we have
$$\mathscr{C}\text{-}\id F=\mathscr{D}\text{-}\pd F^+\leq\mathscr{D}\text{-}\pd [\oplus_{i=0}^tF_{i}(X^{i})]^+
=\mathscr{C}\text{-}\id\oplus_{i=0}^tF_{i}(X^{i})<l.$$
Since the flat resolution (4.1) of $M$ is $\Hom_R(\mathcal{F}(R),-)$-exact, we have that
$F_0(M)$ is a direct summand of $F$ and $F_j(M)$ is a direct summand of $\oplus_{i=0}^tF_{i+j}(X^{i})$
for any $j\geq 1$. Thus $\mathscr{C}$-$\id F_j(M)<l$ for any $0\leq j\leq n-t-1$,
and therefore $M$ satisfies the $\mathscr{C}$-$(l,n-t)$-cocondition.

(2) Let
$$X_{s-1}\to\cdots\to X_1\to X_0\to M\to 0$$
be a $\Hom_R(\mathcal{F}(R),-)$-exact exact sequence in $\Mod R$ with all $X_j$ in $\mathscr{X}$. 
By \cite[Remark 2.3(3) and Corollary 3.7]{Hu2}, we get the following $\Hom_R(\mathcal{F}(R),-)$-exact exact sequence
$$\cdots\to\oplus^{s}_{i=0}F_i(X_{s-i})\to\oplus^{s-1}_{i=0}F_i(X_{s-1-i})\to\cdots\to F_1(X_0)\oplus F_0(X_1)\to F_0(X_0)\to M\to 0$$
in $\Mod R$. It is a flat reolution of $M$. 
Since all $X_j$ satisfy the $\mathscr{C}$-$(l,n)$-cocondition and $m=\min\{n,s\}$, 
it follows that $\mathscr{C}$-$\id\oplus^{j}_{i=0}F_i(X_{j-i})<l$ for any $0\leq j\leq m-1$. 
Since $F_j(M)$ is a direct summand of $\oplus^{j}_{i=0}F_i(X_{j-i})$ for any $j\geq 0$, 
it follows from \cite[Lemma 2.1(2)]{Hu6} that $\mathscr{C}$-$\id F_j(M)<l$ for any $0\leq j\leq m-1$, 
and thus $M$ satisfies the $\mathscr{C}$-$(l,m)$-cocondition.
\end{proof}

As a consequence of Proposition \ref{prop-4.3}, we get the following result.

\begin{corollary}\label{cor-4.4}
Let $R$ be a left and right Noetherian ring with $\id_RR<\infty$. If $R^+$ satisfies the $(l,n)$-cocondition, then it holds that
\begin{itemize} 
\item [$(1)$]
all Gorenstein injective left $R$-modules satisfy the $(l,n)$-cocondition;
\item [$(2)$]
any module $M\in\Mod R$ with $\Gid_RM=t\leq n$ satisfies the $(l,n-t)$-cocondition.
\end{itemize}
\end{corollary}

\begin{proof}
(1) Since $R$ is a right Noetherian ring and $R^+$ satisfies the $(l,n)$-cocondition,  
all injective left $R$-modules satisfy the $(l,n)$-cocondition by Remark \ref{rem-4.2}(3)(a).
Let $M\in\mathcal{GI}(R)$. Then by the definition of Gorenstein injective modules, there exists an exact sequence
$$\cdots\buildrel{f_i}\over\longrightarrow I_i\buildrel{f_{i-1}}\over\longrightarrow\cdots
\buildrel{f_2}\over\longrightarrow I_1\buildrel{f_1}\over\longrightarrow I_0\to M\to 0$$
in $\Mod R$ with all $I_i$ injective and all $\Im f_i$ in $\mathcal{GI}(R)$.
Let $F\in\mathcal{F}(R)$. Since $R$ is a left Noetherian ring with $\id_RR<\infty$,
we have $\id_RF<\infty$ by \cite[Theorem 5.40]{R} and \cite[Theorem 1.1]{Ba}. It follows from \cite[Theorem 2.22]{H} that 
$\Ext^{\geq 1}_R(F,\Im f_i)=0$ for any $i\geq 1$. Thus the above exact sequence is $\Hom_R(F,-)$-exact.
Now putting $\mathscr{C}=\mathcal{I}(R)$ in Proposition \ref{prop-4.3}(2), 
we get that $M$ satisfies the $(l,n)$-cocondition.

(2) By \cite[Theorems 2.1 and 2.2]{F}, we have that 
a module in $\Mod R^{op}$ is flat if and only if its character module is injective, 
and that a module in $\Mod R$ is injective if and only if its character module is flat.
According to (1), the assertion follows by putting $\mathscr{C}=\mathcal{I}(R)$, $\mathscr{X}=\mathcal{GI}(R)$ 
and $\mathscr{D}=\mathcal{F}(R^{op})$ in Proposition \ref{prop-4.3}(1).
\end{proof}

According to Remark \ref{rem-4.2}(1), we obtain the following two corollaries 
by putting $l=1$ in Corollary \ref{cor-4.4}.

\begin{corollary}\label{cor-4.5}
Let $R$ be a left and right Noetherian ring with $\id_RR<\infty$. Then 
$\codom R^+=\infty$ if and only if $\codom M=\infty$ for any $M\in\Mod R$ with $\Gid_RM<\infty$.
\end{corollary}

\begin{corollary}\label{cor-4.6}
Let $R$ be a left and right Noetherian ring with $\id_RR<\infty$. Then for any $M\in\Mod R$, it holds
$$\id_RM+\codom M\geq\Gid_RM+\codom M\geq \codom R^+.$$
\end{corollary}

We also need the following result.

\begin{lemma}\label{lem-4.7}
If $M\in\Mod R$ satisfies the $\mathscr{C}$-$(l,n)$-cocondition (where $n$ is a positive integer or infinite)
and $l\leq\mathscr{C}$-$\id M<\infty$, then 
$$\mathscr{C}\text{-}\FID R\geq\mathscr{C}\text{-}\id M+n.$$
\end{lemma}

\begin{proof}
Since $M$ satisfies the $\mathscr{C}$-$(l,n)$-cocondition, we have $\mathscr{C}$-$\id F_i(M)< l$ for any $0\leq i<n$. 
Consider the following exact sequence 
$$0\to\Omega_\mathcal{F}^n(M)\to F_{n-1}(M)\to\cdots\to F_1(M)\to F_0(M)\to M\to 0,$$
Since $\mathscr{C}$-$\id M\geq l$, it follows from \cite[Theorem 3.9(2.3)]{Hu4} that  
$\mathscr{C}$-$\id\Omega_\mathcal{F}^n(M)=\mathscr{C}$-$\id M+n$, and thus $\mathscr{C}\text{-}\FID R\geq\mathscr{C}$-$\id M+n$.
\end{proof}

The assertion (1) in the following result was proved in \cite[Proposition 4.3(2)]{CIM} when $R$ is an Artinian algebra.

\begin{proposition}\label{prop-4.8}
Let $M\in\Mod R$.
\begin{itemize}
\item [$(1)$] 
If $\id_RM<\infty$ and $M$ is not flat-injective, then 
$$\id_RM+\codom M\leq\FID R.$$ 
\item [$(2)$] 
Assume that $R$ is a left Noetherian ring and $\id_RR<\infty$. If $\codom M\leq \FID R$ and $\Gid_RM<\infty$, then 
$$\Gid_RM+\codom M\leq\FID R.$$ 
\end{itemize}
\end{proposition}

\begin{proof}  
(1) If $M$ is not injective, the assertion follows from Lemma \ref{lem-4.7} by putting $\mathscr{C}=\mathcal{I}(R)$ and $l=1$.
    
Suppose that $M$ is injective. Then $M$ is not flat by assumption. 
If $\codom M=0$, then the assertion follows since $\id_RM<\infty$. 

Now suppose $\codom M\geq 1$ (that is, $F_0(M)$ is injective).
Then $\id_R\Omega^{1}_\mathcal{F}(M)\leq 1$. 
If $\Omega^{1}_\mathcal{F}(M)$ is injective, then $M$ is flat since it is a direct summand of $F_0(M)$
in this case. It is a contradiction. Thus $\id_R\Omega^{1}_\mathcal{F}(M)=1$.

If $\codom M=\infty$, then $\id_R\Omega^{n}_\mathcal{F}(M)=n$ for any $n\geq 1$, 
and thus $\FID R=\infty$. 
If $\codom M=n<\infty$, then $\id_R\Omega^{n}_\mathcal{F}(M)=n$, 
and thus $\FID R\geq n=\codom M$.

(2) If $M$ is Gorenstein injective, then the assertion follows by assumption. Now suppose $1\leq\Gid_RM<\infty$.
When $\FID R=\infty$, there is nothing to prove.  
Suppose $\codom M=n\leq \FID R<\infty$. 
It follows from Remark \ref{rem-4.2}(1) that $\mathcal{GI}(R)$-$\codom M=\codom M=n$
and $M$ satisfies the $\mathcal{GI}(R)$-$(1,n)$-cocondition. Thus we have
\begin{align*}
&\Gid_RM+\codom M=\Gid_RM+\mathcal{GI}(R)\text{-}\codom M=\Gid_RM+n\\
\leq & \FGID R\ \ \ \text{(by putting}\ \mathscr{C}=\mathcal{GI}(R)\ \text{in Lemma \ref{lem-4.7})}\\
= & \FID R\ \ \ \ \ \text{(by Lemma \ref{lem-2.4}(1))}.
\end{align*}
\end{proof}

The following result is dual to Theorem \ref{thm-3.9}.

\begin{theorem}\label{thm-4.9}
Let $R$ be a Gorenstein ring with $\id_RR=\id_{R^{op}}R=n\geq 1$. Then the following statements are equivalent.
\begin{itemize}
\item [$(1)$] $\codom R^+=n$.
\item[$(2)$] For any $M\in\Mod R$ that is not flat-injective and $\id_RM<\infty$, we have
$$\id_RM+\codom M=n.$$
\item[$(3)$] For any cogenerator $M$ for $\Mod R$ that is not flat-injective and $\id_RM<\infty$, we have
$$\id_RM+\codom M=n.$$
\item[$(4)$] For any $M\in\Mod R$ with $\codom M\leq n$, we have
$$\Gid_RM+\codom M=n.$$
\item[$(5)$] For any cogenerator $M$ for $\Mod R$ with $\codom M\leq n$, we have
$$\Gid_RM+\codom M=n.$$
\item[$(6)$] For any Gorenstein injective left $R$-modules $M$ with $\codom M\leq n$, we have
$$\codom M=n.$$
\end{itemize}
\end{theorem}

\begin{proof}
The implications $(2)\Longrightarrow (3)$, $(4)\Longrightarrow (5)+(6)$ are trivial.

Since $\id_{R^{op}}R=n\geq 1$, we have
$\fd_RR^+=n$ by \cite[Theorem 2.2]{F}.
Then the assertion (1) follows by putting $M=R^+$ in any of (3), (5) and (6).
This proves $(3)\Longrightarrow (1)$, $(5)\Longrightarrow (1)$ and $(6)\Longrightarrow (1)$.

Since $\id_RR=n$, it follows from \cite[Theorem 5.40]{R} and \cite[Theorem 1.1]{Ba} 
that all flat left $R$-modules have injective dimension at most $n$.

$(1)\Longrightarrow (2)$ 
Let $M\in\Mod R$ that is not flat-injective and $\id_RM<\infty$.
By (1) and Corollary \ref{cor-4.6}, we have 
$$\id_RM+\codom M\geq\codom R^+=n.$$
Since $R$ is a Gorenstein ring with $\id_RR=\id_{R^{op}}R=n$, we have
$$\id_RM+\codom M\leq \FID R=n$$
by Proposition \ref{prop-4.8}(1) and Lemma \ref{lem-2.4}(2). Thus we conclude that $\id_RM+\codom M=n$.

$(1)\Longrightarrow (4)$ 
Let $M\in\Mod R$ with $\codom M\leq n$. 
By (1) and Corollary \ref{cor-4.6}, we have 
$$\Gid_RM+\codom M\geq\codom R^+=n.$$
Since $R$ is a Gorenstein ring with $\id_RR=\id_{R^{op}}R=n$, 
it follows from \cite[Theorem 1.2]{Hu4} that $\Gid_RM\leq n$. Then
$$\Gid_RM+\codom M\leq\FID R=n$$
by Proposition \ref{prop-4.8}(2) and Lemma \ref{lem-2.4}(2).
It follows that $\Gid_RM+\codom M=n$.
\end{proof}

For an Artinian algebra $R$, we use $\mathbb{D}$ to denote the usual duality between $\mod R$ and $\mod R^{op}$.
The equivalence $(3)\Longleftrightarrow (5)$ 
in the following result was proved in \cite[Corollary 4.4]{CIM}.

\begin{corollary}\label{cor-4.10}
Let $R$ be a Gorenstein Artinian algebra with $\id_RR=\id_{R^{op}}R=n\geq 1$. Then the following statements are equivalent.
\begin{itemize}
\item [$(1)$] $\codom R^+=n$.
\item [$(2)$] $\codom\mathbb{D}(R_R)=n$.
\item [$(3)$] $\dom{_RR}=n$.
\item[$(4)$] For any $M\in\Mod R$ that is not flat-injective and $\id_RM<\infty$, it holds that
$$\id_RM+\codom M=n.$$
\item[$(5)$] For any $M\in\mod R$ that is not flat-injective and $\id_RM<\infty$, it holds that
$$\id_RM+\codom M=n.$$
\item[$(6)$] For any $M\in\Mod R$ with $\codom M\leq n$, it holds that
$$\Gid_RM+\codom M=n.$$
\item[$(7)$] For any $M\in\mod R$ with $\codom M\leq n$, it holds that
$$\Gid_RM+\codom M=n.$$
\end{itemize}
\end{corollary}

\begin{proof}
It is easy to get $(2)\Longleftrightarrow (3)$.
The implications $(4)\Longrightarrow (5)$ and $(6)\Longrightarrow (7)$ are trivial. 
By Theorem \ref{thm-4.9}, we have $(1)\Longleftrightarrow (4)\Longleftrightarrow (6)$.
The assertion (2) follows by putting $M=D(R_R)$ in either (5) or (7).
This proves $(5)\Longrightarrow (2)$ and $(7)\Longrightarrow (2)$.
Since $\mathbb{D}(R_R)$ is an injective cogenerator for $\Mod R$,
we have $\codom\mathbb{D}(R_R)=\codom R^+$ by Remark \ref{rem-4.2}(3)(c), 
and thus we get $(1)\Longleftrightarrow (2)$.
\end{proof}

We end this section by the following question.

\begin{question}\label{ques-4.11}
{\rm Is the condition ``$R$ is an Artinian algebra" necessary for $(1)\Longleftrightarrow (5)\Longleftrightarrow (7)$
in Corollary \ref{cor-4.10}? That is, when $R$ is a Gorenstein ring with $\id_RR=\id_{R^{op}}R=n\geq 1$, are the following statements equivalent?
\begin{itemize}
\item [$(1)$] $\codom R^+=n$.
\item[$(2)$] For any $M\in\mod R$ that is not flat-injective and $\id_RM<\infty$, it holds that
$$\id_RM+\codom M=n.$$
\item[$(3)$] For any $M\in\mod R$ with $\codom M\leq n$, it holds that
$$\Gid_RM+\codom M=n.$$
\end{itemize}
By Theorem \ref{thm-4.9}, we have $(1)\Longrightarrow (2)$ and $(1)\Longrightarrow (3)$. But, we do not know whether the converses hold true or not.}
\end{question}

\section{An equality}

In this section, we investigate the relation between $\fdom{_RR}$ and $\codom(_RR)^+$. 

\begin{lemma}\label{lem-5.1}
It holds that
\begin{itemize}
\item [$(1)$] if $R$ is a left Noetherian ring, then $\codom(_RR)^+\geq\fdom{_RR}$;
\item [$(2)$] for a right Noetherian ring $R$, if $\codom(_RR)^+\geq 1$, then $\fdom{_RR}\geq 1$.
\end{itemize}
\end{lemma}

\begin{proof}
Assertion (1) follows from \cite[Proposition 4.3]{Hu5}, 
and assertion (2) follows from \cite[Lemma 4.8(1)]{Hu5}. 
\end{proof}

The following result yields that the assertions (fd-1) and (cd-1) in Theorem \ref{thm-1.1} are equivalent.
In addition, combining this result with Remark \ref{rem-3.11}(2), we have that all conditions in Theorem \ref{thm-1.1}
are equivalent when $n\geq 2$. 

\begin{theorem}\label{thm-5.2}
For a left and right Noetherian ring $R$, we have
$$\codom(_RR)^+=\fdom{_RR}.$$
\end{theorem}

\begin{proof}
We claim that for any $n\geq 1$, if $\codom(_RR)^+\geq n$, then $\fdom{_RR}\geq n$. 
We proceed by induction on $n$. The case for $n=1$ follows from Lemma \ref{lem-5.1}(2).

Now suppose $n\geq 2$. For simplicity, write $F_i:=F_i((_RR)^+)$ for any $i\geq 0$, that is, 
$$\cdots \to F_i\to \cdots\to F_1\to F_0\to (_RR)^+ \to 0\eqno{(5.1)}$$ 
is a minimal flat resolution of $(_RR)^+$. Then $F_i$ is flat-injective for any $0\leq i\leq n-1$.
Since $R$ is a right Noetherian ring, it follows from \cite[Theorems 2.1 and 2.2]{F}
that $(_RR)^{++}$ is flat and ${F_i}^+$ is flat-injective for any $0\leq i\leq n-1$.

By the proof of \cite[Proposition 5.3.9]{EJ}, there exists a pure exact sequence 
$$0\to{_RR}\to(_RR)^{++}\to C \to 0.\eqno{(5.2)}$$ 
Since the class of flat left $R$-modules is closed pure quotient modules, we have that $C$ is flat. 
By the induction hypothesis, we have $\fdom{_RR}\geq n-1$. Since 
$R$ is a left Noetherian ring, we have $\fdom C\geq n-1$ by \cite[Corollary 3.2]{Hu5}, that is, in a minimal injective coresolution
$$0\to C\to E^0(C)\to E^1(C)\to\cdots\to E^{i}(C)\to\cdots\eqno{(5.3)}$$
of $C$, we have that $E^i(C)$ is flat for any $0\leq i\leq n-2$.
 
The exact sequence (5.1) yields an injective coresolution 
$$0\to (_RR)^{++}\to {F_0}^+\to {F_1}^+\to\cdots\to {F_i}^+\to\cdots\eqno{(5.4)}$$
of $(_RR)^{++}$. Now, applying \cite[Theorem 3.8]{Hu2} to the exact sequences (5.2)--(5.4) yields an injective coresolution
$$0\to{_RR}\to {F_0}^+ \to {F_1}^+\oplus E^0(C)\to {F_2}^+\oplus E^1(C)\to\cdots\to{F_i}^+\oplus E^{i-1}(C)\to\cdots$$
of $_RR$, where ${F_i}^+\oplus E^{i-1}(C)$ are flat for any $0\leq i\leq n-1$ (note: $E^{-1}(C)=0$).
Notice that $E^i(_RR)$ is a direct summand of ${F_i}^+\oplus E^{i-1}(C)$ for any $i\geq 0$, so
$E^i(_RR)$ is flat for any $0\leq i\leq n-1$, and thus $\fdom\geq n$. The claim is proved.

By this claim, we have $\codom(_RR)^+\leq\fdom{_RR}$. Now the assertion follows from Lemma \ref{lem-5.1}(1).
\end{proof}
 
By Theorem \ref{thm-5.2} and \cite[Theorem]{Ho}, we obtain the following result.

\begin{corollary}\label{cor-5.3}
For a left and right Noetherian ring $R$, we have
$$\codom(_RR)^+=\fdom{_RR}=\fdom{R_R}=\codom(R_R)^+.$$
\end{corollary}

\vspace{0.5cm}

\section*{Acknowledgements} 
The research work was supported partially by the National Natural Science Foundation of China (Grant 12371038).
The authors thank the referee for very useful suggestions.

\end{document}